\documentclass[11pt,letterpaper]{article}
\usepackage[letterpaper,margin=.88in,top=.88in,bottom=.83in,headheight=15pt,headsep=15pt,footskip=.43in]{geometry}
\usepackage{amsmath,amssymb,amsthm,booktabs,microtype}
\usepackage{tikz}
\usepackage{hyperref}
\definecolor{ink}{HTML}{143747}
\definecolor{sea}{HTML}{006B6B}
\definecolor{sky}{HTML}{D9EFEC}
\definecolor{paperblue}{HTML}{E3EDF8}
\definecolor{sand}{HTML}{F7E3C3}
\definecolor{gridblue}{RGB}{163,183,211}
\definecolor{foldred}{RGB}{237,54,36}
\definecolor{foldblue}{RGB}{0,111,255}
\definecolor{orbitgold}{RGB}{250,157,0}
\definecolor{widthpurple}{RGB}{164,0,199}
\definecolor{linkblue}{RGB}{0,51,178}
\hypersetup{colorlinks=true,linkcolor=linkblue,citecolor=linkblue,urlcolor=linkblue,
 pdfauthor={Nurdin Takenov},pdfdisplaydoctitle=true,
 pdftitle={Common Unit-Grid Unfoldings of Pairs and Families of Rectangular Envelopes},
 pdfsubject={Staircase constructions for pairs and arbitrarily large families of rectangular grid envelopes},
 bookmarksnumbered=true}
\newcommand{\Z}{\mathbb Z}

\newtheorem{theorem}{Theorem}
\newtheorem{lemma}{Lemma}
\makeatletter
\renewcommand{\section}{\@startsection{section}{1}{0pt}{2.2ex plus .2ex minus .2ex}{1.1ex}{\normalfont\Large\bfseries}}
\renewcommand{\subsection}{\@startsection{subsection}{2}{0pt}{1.7ex plus .2ex minus .2ex}{.8ex}{\normalfont\large\bfseries}}
\renewcommand{\@maketitle}{%
  \begingroup\centering\setlength{\parskip}{0pt}%
  {\LARGE\bfseries\@title\par}\vspace{10pt}%
  {\large\@author\par}%
  \endgroup}
\makeatother
\newcommand{\figcaption}[2]{\par\refstepcounter{figure}\label{#1}%
 \begingroup\small\setlength{\parskip}{2pt}%
 \textbf{\ifnum\value{figure}>3\relax\revisioncolor\fi Figure~\thefigure.}\enspace #2\par\endgroup}
\tikzset{papergrid/.style={color=gridblue,line width=.32pt},
 pen/.style={draw=black,line width=.93pt,line join=round,line cap=round},
 fold/.style={line width=.86pt,dash pattern=on 1.9pt off 1.4pt},
 dimension/.style={<->,>=stealth,line width=1.12pt,line cap=round}}
\newcommand{\papergrid}[2]{%
 \foreach \i in {0,...,#1}{\draw[papergrid] (\i,-.28)--(\i,#2.28);}
 \foreach \j in {0,...,#2}{\draw[papergrid] (-.28,\j)--(#1.28,\j);}}
\newcommand{\twoenvelopes}{%
\begin{tikzpicture}[x=.488cm,y=.488cm]
 \papergrid{11}{6}
 \draw[pen] (0,0) rectangle (1,6);
 \draw[pen] (4,0) rectangle (6,6);
 \draw[pen] (9,0) rectangle (11,3);
 \draw[fold,foldred] (5,0)--(5,6);
 \draw[fold,foldblue] (4,3)--(6,3);
 \draw[foldred,line width=1.05pt,line cap=round,line join=round]
     (3,3)--(2,3) (2.23,3.23)--(2,3)--(2.23,2.77);
 \draw[foldblue,line width=1.05pt,line cap=round,line join=round]
     (7,3)--(8,3) (7.77,3.23)--(8,3)--(7.77,2.77);
\end{tikzpicture}}
\newcommand{\tileoutline}{(0,1)--(2,1)--(2,0)--(3,0)--(3,1)--(5,1)--
  (5,3)--(3,3)--(3,4)--(1,4)--(1,2)--(0,2)--cycle}
\newcommand{\orbitmark}{\fill[orbitgold,opacity=.4196] (1.5,1.5) circle[radius=.46];}
\newcommand{\orbitpicture}{%
\begin{tikzpicture}[x=.486cm,y=-.486cm]
 \papergrid{20}{14}
 \foreach \dx in {0,6} {
   \foreach \dy in {0,4,8} {
     \begin{scope}[shift={(\dx,\dy)}]
       \orbitmark
       \draw[fold,dash pattern=on 1.72pt off 1.737pt,dash phase=.86pt] \tileoutline;
       \begin{scope}[shift={(8,6)},rotate=180]
         \orbitmark
         \draw[fold,dash pattern=on 1.72pt off 1.737pt,dash phase=.86pt] \tileoutline;
       \end{scope}
     \end{scope}
   }
 }
 \begin{scope}[shift={(15,0)}]
   \orbitmark
   \draw[pen] \tileoutline;
   \draw[fold] (1,1)--(1,2) (2,1)--(3,1) (4,1)--(4,3) (1,3)--(3,3);
 \end{scope}
\end{tikzpicture}}
\newcommand{\stairpicture}{%
\begin{tikzpicture}[x=.816cm,y=.816cm]
 \papergrid{8}{8}
 \draw[pen] (0,0)--(4,0)--(4,1)--(5,1)--(5,3)--(6,3)--(6,5)--
 (7,5)--(7,7)--(8,7)--(8,8)--(4,8)--(4,7)--(3,7)--(3,5)--
 (2,5)--(2,3)--(1,3)--(1,1)--(0,1)--cycle;
 \foreach \y/\l/\r in {1/1/4,2/1/5,3/2/5,4/2/6,5/3/6,6/3/7,7/4/7}{
  \draw[fold] (\l,\y)--(\r,\y);}
 \foreach \y/\r/\k in {1/1/1,2/1/2,3/2/3}{
  \draw[dimension,foldblue] (0,\y+.46)--(\r,\y+.46);
  \node[font=\small,text=foldblue,inner sep=.5pt] at (.5*\r,\y+.745) {$x_{\k}$};}
 \draw[dimension,widthpurple] (.14,.54)--(3.86,.54);
 \node[font=\small,text=widthpurple] at (2,.24) {$w$};
 \draw[dimension,widthpurple] (1.14,1.44)--(4.86,1.44);
 \node[font=\small,text=widthpurple] at (3,1.73) {$w$};
 \draw[dimension,widthpurple] (1.14,2.44)--(4.86,2.44);
 \node[font=\small,text=widthpurple] at (3,2.73) {$w$};
\end{tikzpicture}}

\newcommand{\panelcell}[3]{%
 \ifnum#3<0
   \filldraw[fill=sand,draw=ink,line width=.38pt] (#1,#2) rectangle ++(1,1);
 \else
   \filldraw[fill=sky,draw=ink,line width=.38pt] (#1,#2) rectangle ++(1,1);
 \fi
 \node[font=\sffamily\scriptsize,text=ink,inner sep=0pt]
   at ({#1+.5},{#2+.5}) {\scalebox{.84}{$#3$}};}
\newcommand{\netpicture}{%
 \begin{tikzpicture}[x=1cm,y=1cm]
  \begin{scope}[shift={(.94,.44)},x=.48cm,y=.48cm]
    \foreach \y/\s in {0/0,1/1,2/1,3/2,4/2,5/3,6/3,7/4,8/4,9/5,10/5,11/6}{
      \foreach \i in {0,1}{
       \filldraw[fill=paperblue,draw=ink,line width=.38pt] ({\s+\i},\y) rectangle ++(1,1);
      }
      \node[anchor=east,font=\scriptsize,text=sea,inner sep=1.5pt] at (\s,{\y+.5}) {$\s$};
    }
  \end{scope}
  \begin{scope}[shift={(7.00,.44)},x=.48cm,y=.48cm]
   \foreach \y/\s/\m/\n in {0/0/-1/1,1/1/3/4,2/1/5/6,3/2/8/-8,4/2/10/-10,
    5/3/-12/-11,6/3/12/11,7/4/9/-9,8/4/7/-7,9/5/-5/-6,10/5/-3/-4,11/6/-2/2}{
      \panelcell{\s}{\y}{\m}\panelcell{\s+1}{\y}{\n}}
  \end{scope}
  \begin{scope}[shift={(11.06,.44)},x=.48cm,y=.48cm]
   \foreach \y/\s/\m/\n in {0/0/-1/1,1/1/4/5,2/1/7/8,3/2/11/12,4/2/-11/-12,
    5/3/-9/9,6/3/-6/6,7/4/3/2,8/4/-3/-2,9/5/-5/-4,10/5/-8/-7,11/6/-10/10}{
      \panelcell{\s}{\y}{\m}\panelcell{\s+1}{\y}{\n}}
  \end{scope}
  \node[font=\small,text=ink] at (2.86,-.08) {Offsets $x_y$};
  \node[font=\small,text=ink] at (7.92,-.08) {Net for $E(2,6)$};
  \node[font=\small,text=ink] at (12.98,-.08) {Net for $E(3,4)$};
 \end{tikzpicture}}

\definecolor{netgray}{RGB}{188,188,188}
\definecolor{netfold}{RGB}{0,87,195}
\tikzset{
 netedge/.style={draw=ink,line width=.95pt,line join=miter},
 netgrid/.style={draw=netgray,line width=.52pt},
 netcrease/.style={draw=netfold,line width=1.18pt,
  dash pattern=on 2.60pt off 2.06667pt,dash phase=3.63333pt,line cap=butt}}
\newcommand{\envelopefolds}[3]{%
  \draw[netgrid] foreach \i in {0,...,14}
     {({\i+1},{2*\i+1}) -- ++(1,0)};
  \foreach \i in {1,...,14}{
    \pgfmathtruncatemacro{\vrem}{mod(\i,#1)}
    \pgfmathtruncatemacro{\hrem}{mod(\i,#2)}
    \ifnum\vrem=0 \def\vstyle{netcrease}\else\def\vstyle{netgrid}\fi
    \ifnum\hrem=0 \def\hstyle{netcrease}\else\def\hstyle{netgrid}\fi
    \draw[\vstyle] ({\i+1},{2*\i-1}) -- ++(0,2);
    \draw[\hstyle] (\i,{2*\i}) -- ++(2,0);
  }
  \draw[netcrease] (1,0)--(1,1) (16,29)--(16,30);
  \draw[netedge] (0,0)--(2,0)--(2,1)
    foreach \i in {1,...,14}{-- ++(1,0)-- ++(0,2)}
    -- ++(1,0)-- ++(0,1)-- ++(-2,0)-- ++(0,-1)
    foreach \i in {1,...,14}{-- ++(-1,0)-- ++(0,-2)}
    -- ++(-1,0)--cycle;
  \node[text=ink,font=\large\bfseries,inner sep=0pt] at (16,31.17)
     {$\mathbf{#3}$};}
\newcommand{\fourfoldings}{%
  \begin{tikzpicture}[x=14pt,y=14pt]
    \begin{scope}\envelopefolds{1}{15}{1\times30}\end{scope}
    \begin{scope}[shift={(5.15,-3)}]\envelopefolds{15}{1}{2\times15}\end{scope}
    \begin{scope}[shift={(10.30,-6)}]\envelopefolds{3}{5}{3\times10}\end{scope}
    \begin{scope}[shift={(15.45,-9)}]\envelopefolds{5}{3}{5\times6}\end{scope}
    \node[anchor=west,inner sep=0pt,font=\large\bfseries,text=ink]
        at (0,31.17) {Four foldings of $N_{15}$};
    \node[anchor=west,inner sep=0pt,font=\normalsize,text=ink]
        at (0,29.75) {$n=30$\quad$\cdot$\quad 60 unit squares};
    \foreach \yy/\kind/\lab in {27.4/netedge/Boundary,26/netgrid/Unit grid,24.6/netcrease/Fold}{
      \draw[\kind] (0,\yy)--(2,\yy);
      \node[anchor=west,font=\small,text=ink,inner sep=0pt] at (2.62,\yy) {\lab};}
  \end{tikzpicture}}

\newif\ifshowchanges
\showchangesfalse
\definecolor{revisionred}{RGB}{183,13,25}
\newcommand{\revisioncolor}{\ifshowchanges\color{revisionred}\else\color{black}\fi}
\newcommand{\revised}[1]{{\revisioncolor #1}}
\definecolor{firstHinge}{HTML}{8429AB}
\definecolor{stairInk}{HTML}{162F48}
\definecolor{stairA}{HTML}{105EAE}
\definecolor{stairB}{HTML}{B34A0B}
\definecolor{stairFillA}{HTML}{D3E8FB}
\definecolor{stairFillB}{HTML}{FDE2BF}
\definecolor{stairGrid}{HTML}{B0BAC3}
\tikzset{
  stair outline/.style={draw=stairInk,line width=.85pt,line join=round},
  stair split/.style={draw=stairInk,line width=.75pt,dash pattern=on 2.4pt off 1.6pt},
  stair dim/.style={draw=stairInk,>=stealth,<->,line width=.55pt},
  stair mark/.style={fill=stairInk,draw=white,line width=.45pt},
  stair text/.style={font=\small,text=stairInk,inner sep=1.5pt}
}

\newcommand{\foldingstrip}{%
\begin{tikzpicture}[x=1pt,y=1pt,stair text,
   guide/.style={draw=stairGrid!82,line width=.36pt},
   strip number/.style={font=\sffamily\bfseries\scriptsize,
                        text=stairInk,inner sep=0pt},
   face piece/.style={draw=stairInk,line width=.55pt,line join=round},
   face number/.style={font=\sffamily\bfseries\small,text=stairInk,inner sep=0pt},
   first hinge/.style={draw=firstHinge,line width=1.45pt,dash pattern=on 2.4pt off 1.2pt}]
 \begin{scope}[x=17.7pt,y=17.7pt]
   \foreach \x in {2,4,6,8,10,12}{
     \draw[guide] (\x,0)--(\x,12);
     \node[below=2pt] at (\x,0) {$\x$};}
   \foreach \y in {3,6,9,12}{
     \draw[guide] (0,\y)--(13,\y);
     \node[left=2pt] at (0,\y) {$\y$};}
   \draw[->,>=stealth,stairInk,line width=.55pt] (0,0)--(13.68,0) node[right] {$X$};
   \draw[->,>=stealth,stairInk,line width=.55pt] (0,0)--(0,12.85) node[above] {$Y$};
   \node[below left] at (0,0) {$0$};
   \node[fill=white,inner sep=1.6pt] at (3,10.5) {$P$};
   \fill[stairFillA] (0,0)--(1,0)--(2,1)--(2,2)--cycle;
   \fill[stairFillB] (2,2)--(2,1)--(4,3)--(3,3)--cycle;
   \fill[stairFillA] (3,3)--(4,3)--(4,4)--cycle;
   \fill[stairFillB] (4,4)--(4,3)--(6,5)--(6,6)--cycle;
   \fill[stairFillA] (6,6)--(6,5)--(7,6)--cycle;
   \fill[stairFillB] (6,6)--(7,6)--(8,7)--(8,8)--cycle;
   \fill[stairFillA] (8,8)--(8,7)--(10,9)--(9,9)--cycle;
   \fill[stairFillB] (9,9)--(10,9)--(10,10)--cycle;
   \fill[stairFillA] (10,10)--(10,9)--(12,11)--(12,12)--cycle;
   \fill[stairFillB] (12,12)--(12,11)--(13,12)--cycle;
   \draw[stair split] (3,3)--(4,3);
   \draw[stair split] (4,4)--(4,3);
   \draw[stair split] (6,6)--(6,5);
   \draw[stair split] (6,6)--(7,6);
   \draw[stair split] (8,8)--(8,7);
   \draw[stair split] (9,9)--(10,9);
   \draw[stair split] (10,10)--(10,9);
   \draw[stair split] (12,12)--(12,11);
   \draw[stair outline] (0,0)--(1,0)--(13,12)--(12,12)--cycle;
   \draw[first hinge] (2,1)--(2,2);
   \node[strip number] at (1.25,0.75) {1};
   \node[strip number] at (2.75,2.25) {2};
   \node[strip number] at (3.705,3.295) {3};
   \node[strip number] at (5.0,4.5) {4};
   \node[strip number] at (6.295,5.705) {5};
   \node[strip number] at (7.25,6.75) {6};
   \node[strip number] at (8.75,8.25) {7};
   \node[strip number] at (9.705,9.295) {8};
   \node[strip number] at (11.0,10.5) {9};
   \node[strip number] at (12.31,11.745) {10};
 \end{scope}
 \node[font=\normalsize] at (365,202) {$E(2,3)$};
 \begin{scope}[shift={(279,54)},x=36pt,y=36pt]
   \fill[stairFillA] (0,0) rectangle (2,3);
   \draw[face piece] (0,0)--(1,0)--(2,1)--(2,2)--cycle;
   \node[face number] at (1.25,0.75) {1};
   \draw[face piece] (1,3)--(0,3)--(0,2)--cycle;
   \node[face number] at (0.333,2.667) {3};
   \draw[face piece] (2,0)--(2,1)--(1,0)--cycle;
   \node[face number] at (1.667,0.333) {5};
   \draw[face piece] (0,2)--(0,1)--(2,3)--(1,3)--cycle;
   \node[face number] at (0.75,2.25) {7};
   \draw[face piece] (2,2)--(2,3)--(0,1)--(0,0)--cycle;
   \node[face number] at (1.0,1.5) {9};
   \draw[stair outline] (0,0) rectangle (2,3);
   \draw[first hinge] (2,1)--(2,2);
   \node[above=4pt,text=stairA] at (1,3) {Face $0$};
 \end{scope}
 \begin{scope}[shift={(379,54)},x=36pt,y=36pt]
   \fill[stairFillB] (0,0) rectangle (2,3);
   \draw[face piece] (2,2)--(2,1)--(0,3)--(1,3)--cycle;
   \node[face number] at (1.25,2.25) {2};
   \draw[face piece] (0,2)--(0,3)--(2,1)--(2,0)--cycle;
   \node[face number] at (1.0,1.5) {4};
   \draw[face piece] (2,0)--(1,0)--(0,1)--(0,2)--cycle;
   \node[face number] at (0.75,0.75) {6};
   \draw[face piece] (1,3)--(2,3)--(2,2)--cycle;
   \node[face number] at (1.667,2.667) {8};
   \draw[face piece] (0,0)--(0,1)--(1,0)--cycle;
   \node[face number] at (0.333,0.333) {10};
   \draw[stair outline] (0,0) rectangle (2,3);
   \draw[first hinge] (2,1)--(2,2);
   \node[above=4pt,text=stairB] at (1,3) {Face $1$};
 \end{scope}
 \draw[stair split] (284,27)--(306,27);
 \node[right=3pt] at (306,27) {Fold};
 \draw[first hinge] (368,27)--(390,27);
 \node[right=3pt] at (390,27) {First fold};
\end{tikzpicture}}

\newcommand{\wideningstrip}{%
\begin{tikzpicture}[x=1pt,y=1pt,stair text]
 \begin{scope}[shift={(10,27)},x=19pt,y=19pt]
   \fill[stairFillA] (0,0)--(1,0)--(3,2)--(2,2)--cycle;
   \fill[stairFillB] (2,2)--(3,2)--(5,4)--(4,4)--cycle;
   \draw[stair outline] (0,0)--(1,0)--(5,4)--(4,4)--cycle;
   \draw[stair split] (2,2)--(3,2);
   \draw[stair dim] (0,-.40)--(1,-.40) node[midway,below=2pt] {$1$};
   \draw[stair dim] (-.38,0)--(-.38,4) node[midway,left] {$2pq$};
   \node[above] at (4.5,4) {$P$};
 \end{scope}
 \draw[->,>=stealth,stairInk,thick] (116,65)--(152,65);
 \node[above] at (134,68) {$g,r$};
 \begin{scope}[shift={(171,9)},x=7pt,y=7pt]
   \fill[stairFillA] (0,0)--(2,0)--(6,8)--(4,8)--cycle;
   \fill[stairFillB] (4,8)--(6,8)--(10,16)--(8,16)--cycle;
   \draw[stair outline] (0,0)--(2,0)--(10,16)--(8,16)--cycle;
   \draw[stair split] (4,8)--(6,8);
   \draw[stair mark] (4,8) circle[radius=2.3pt] node[above left] {$C$};
   \draw[stair dim] (0,-1.1)--(2,-1.1) node[midway,below=2pt] {$g$};
   \draw[stair dim] (11,0)--(11,8) node[midway,right] {$H$};
   \draw[stair dim] (11,8)--(11,16) node[midway,right] {$H$};
 \end{scope}
 \draw[->,>=stealth,stairInk,thick] (276,65)--(312,65);
 \node[above] at (294,68) {$180^\circ$};
 \begin{scope}[shift={(328,17)},x=12pt,y=12pt]
   \fill[stairFillB] (0,0)--(2,0)--(6,8)--(4,8)--cycle;
   \fill[stairFillA] (2,0)--(4,0)--(8,8)--(6,8)--cycle;
   \draw[stair outline] (0,0)--(4,0)--(8,8)--(4,8)--cycle;
   \draw[stair split] (2,0)--(6,8);
   \draw[stair mark] (2,0) circle[radius=2.3pt];
   \draw[stair mark] (6,8) circle[radius=2.3pt] node[above=2pt] {$C+(g,0)$};
   \draw[stair dim] (0,-.67)--(4,-.67) node[midway,below=2pt] {$2g$};
   \draw[stair dim] (8.65,0)--(8.65,8) node[midway,right] {$H$};
 \end{scope}
\end{tikzpicture}}

\newcommand{\gridpaths}{%
\begin{tikzpicture}[x=1pt,y=1pt,stair text]
 \foreach \origin/\choice in {0/0,151/1,302/2}{
  \begin{scope}[shift={(\origin,0)},x=12pt,y=12pt]
   \ifcase\choice
      \def\firstpart{(0,0)--(2,4)}
      \def\secondpart{(2,4)--(4,8)}
      \def\shape{(0,0)--(2,4)--(4,8)--(8,8)--(6,4)--(4,0)--cycle}
      \def\paneltitle{Sloping sides}
   \or
      \def\firstpart{(0,0)--(0,1)--(2,1)--(2,4)}
      \def\secondpart{(2,4)--(2,7)--(4,7)--(4,8)}
      \def\shape{(0,0)--(0,1)--(2,1)--(2,7)--(4,7)--(4,8)--(8,8)--(8,7)--(6,7)--(6,1)--(4,1)--(4,0)--cycle}
      \def\paneltitle{One horizontal run in $L$}
   \or
      \def\firstpart{(0,0)--(0,1)--(1,1)--(1,3)--(2,3)--(2,4)}
      \def\secondpart{(2,4)--(2,5)--(3,5)--(3,7)--(4,7)--(4,8)}
      \def\shape{(0,0)--(0,1)--(1,1)--(1,3)--(2,3)--(2,5)--(3,5)--(3,7)--(4,7)--(4,8)--(8,8)--(8,7)--(7,7)--(7,5)--(6,5)--(6,3)--(5,3)--(5,1)--(4,1)--(4,0)--cycle}
      \def\paneltitle{Two horizontal runs in $L$}
   \fi
   \begin{scope}
     \clip \shape;
     \fill[stairFillA!74] (0,0) rectangle (8,4);
     \fill[stairFillB!68] (0,4) rectangle (8,8);
     \draw[stairGrid,step=12pt,line width=.35pt] (0,0) grid (8,8);
   \end{scope}
   \ifnum\choice>0
    \draw[dashed,stairInk!53,line width=.52pt] (0,0)--(4,8) (4,0)--(8,8);
   \fi
   \draw[stair outline] \shape;
   \foreach \dx in {0,4}{
    \begin{scope}[shift={(\dx,0)}]
     \draw[stairA,line width=1.2pt] \firstpart;
     \draw[stairB,line width=1.2pt] \secondpart;
    \end{scope}
   }
   \draw[stair mark] (2,4) circle[radius=2.3pt] node[left=2pt] {$V_1$};
   \node[below=4pt] at (4,0) {\paneltitle};
  \end{scope}
 }
\end{tikzpicture}}

\title{Common Unit-Grid Unfoldings of\\[2pt]
Pairs and Families of Rectangular Envelopes}
\author{Nurdin Takenov}
\date{}

\begin{document}
\pdfbookmark[0]{Common Unit-Grid Unfoldings of Pairs and Families of Rectangular Envelopes}{title}
\maketitle

\begin{abstract}
\noindent
Two rectangular envelopes with integer side lengths admit a common unit-grid
unfolding if and only if their surface areas are equal. We give an explicit
formula for the row offsets of a staircase and prove that it covers each face
square exactly once. Varying a coprime factorization while keeping the staircase
fixed gives arbitrarily large families of pairwise noncongruent envelopes
with a common unit-grid unfolding. For every square-free positive integer $n$, all rectangular grid
envelopes of surface area $2n$ share one such unfolding. The same holds if
one prime factor of $n$ occurs twice or three times and all others occur once.

\par\smallskip
{\footnotesize
\par}
\end{abstract}

\section{Introduction}\label{sec:result}
\begingroup
\linespread{.94}\selectfont
\setlength{\parskip}{2pt plus .8pt minus 1pt}

A rectangular envelope $E(A,B)$, also called a rectangle dihedron or a doubly
covered rectangle~\cite{fourfive}, consists of two labeled copies of
$[0,A]\times[0,B]$ identified pointwise along their perimeters.
It is a flat polyhedral sphere with four cone points of angle $\pi$ at the corners.
For positive integers $A,B$ we call it a \emph{grid envelope}. Its two faces
contain $2AB$ unit squares in total.

Following Alexandrov~\cite[Chapter~I, $\mathsection$3, pp.~16--17]{alexandrov},
doubly covered convex polygons may be regarded as an extreme case of convex
polyhedra. We can also consider an envelope as a box with zero height.

A unit-grid unfolding of an envelope is a simple, hole-free, edge-connected planar polyomino $N$,
together with a cellwise isometry from its unit squares onto the $2AB$ distinct face squares of $E(A,B)$,
such that (i) every face square occurs exactly once; (ii) each pair of unit squares sharing an edge in $N$
maps to the corresponding two surface squares along a valid common grid edge; and (iii) the remaining
boundary unit edges are paired to reconstruct exactly the envelope. For the nets constructed below,
the image of the boundary is a grid-edge cut tree spanning the four cone points,
as shown in Lemma~\ref{lem:disk}. We
do not require a collision-free continuous folding motion. An envelope may be rotated independently when comparing its metric with a planar net.

A \emph{common unit-grid unfolding} uses the same polyomino for every
envelope in a family. The map to the surface and the boundary pairing may
depend on the envelope. Equal surface area is necessary. Is it sufficient
for a pair? Figure~\ref{fig:one} shows a common unfolding of $E(1,6)$
and $E(2,3)$.

For pairs such as $E(1,9)$ and $E(3,3)$ the answer is less obvious.

\begin{theorem}\label{thm:main}
If $a, b, c, d$ are positive integers with $ab = cd$, then $E(a, b)$ and $E(c, d)$ have a common
unit-grid unfolding of exactly $2ab$ squares.
\end{theorem}

For congruent rectangles we may use a $2a\times b$ rectangle after rotating
one envelope if necessary. In the proof for noncongruent rectangles we assume
$a\notin\{c,d\}$.

The unfolding in Theorem~\ref{thm:main} may depend on the chosen pair.
Can one polyomino serve an entire family?

\begingroup
\begin{theorem}\label{thm:arbitrarily-many}
For every positive integer $k$, there exist $k$ pairwise noncongruent
rectangular grid envelopes admitting a common unit-grid unfolding.
\end{theorem}

\begin{theorem}\label{thm:all-shapes}
Let $n$ be a positive integer. Suppose that all exponents in its prime
factorization are $1$, except possibly one exponent equal to $2$ or $3$.
Then all rectangular grid envelopes of surface area $2n$ admit a common
unit-grid unfolding.
\end{theorem}
\endgroup

Section~\ref{sec:model} describes the geometry and grid of an envelope.
Sections~\ref{sec:proof} and~\ref{sec:formula} construct the staircase and prove
Theorem~\ref{thm:main}. Section~\ref{sec:examples} gives an example and computational
checks. Section~\ref{sec:several} proves Theorems~\ref{thm:arbitrarily-many}
and~\ref{thm:all-shapes}. Section~\ref{sec:related} relates these results to earlier work.\par
\endgroup

\newpage
{\centering
\twoenvelopes
\figcaption{fig:one}{Common grid unfolding of envelopes $1\times6$ and $2\times3$.}
\par}

\section{The geometry of an envelope and its grid squares}\label{sec:model}
\begingroup
\setlength{\parskip}{2.6pt plus 1pt minus 1pt}
\setlength{\abovedisplayskip}{4pt plus 1pt minus 1pt}
\setlength{\belowdisplayskip}{4pt plus 1pt minus 1pt}
\setlength{\abovedisplayshortskip}{2pt}

\subsection{The geometric model}

Let $A,B>0$. Tile the plane by translates of the rectangle
$[h,h+A]\times[0,B]$, where $h\in\mathbb R$ is a horizontal offset.
Map this rectangle to face~$0$ of $E(A,B)$, taking $(h,0)$ to its
lower-left corner. Whenever we cross a side of a rectangle, reflect
the corresponding coordinate and switch faces. The two maps agree
along the common side because the faces of the envelope are glued
pointwise along their perimeters. Crossing a horizontal and a vertical
side in either order gives the same result.

Two successive reflections in parallel sides give a translation
through twice the distance between them. Reflections in two
perpendicular sides give a half-turn about their intersection.
Accordingly, put
\[
 O=(h,0),\qquad
 \Lambda_{A,B}=2A\mathbb Z\times 2B\mathbb Z,\qquad
 J_h(P)=2O-P.
\]
The translations by vectors in $\Lambda_{A,B}$ and the half-turn
$J_h$ generate the group of planar isometries
\begin{equation}\label{eq:gamma}
 \Gamma_{A,B}^{h}
 =\bigl\{P\mapsto O+\varepsilon(P-O)+\lambda
       \mid \varepsilon\in\{1,-1\},\ \lambda\in\Lambda_{A,B}\bigr\}.
\end{equation}
Every element of this group is either a translation or a half-turn.

To describe the folding map $F$ explicitly, let $P=(x,y)$ and take
the least nonnegative residues
\[
 X=(x-h)\bmod 2A,\qquad Y=y\bmod 2B.
\]
Put
\[
 \xi=\min\{X,2A-X\},\qquad
 \eta=\min\{Y,2B-Y\}.
\]
Away from the sides of the tiling, the image of $P$ is
\begin{equation}\label{eq:face_map}
 F(P)=\bigl((\mathbf 1_{X>A}+\mathbf 1_{Y>B})\bmod 2,\ \xi,\ \eta\bigr),
\end{equation}
where the first entry specifies the face and the remaining two entries
give the coordinates on that face. On the perimeter of a face the two
face labels represent the same point.

On the translation torus $\mathbb R^2/\Lambda_{A,B}$, an interior
coordinate pair $(\xi,\eta)$ has four lifts, obtained by choosing
independently
\[
 X\in\{\xi,2A-\xi\},\qquad
 Y\in\{\eta,2B-\eta\}.
\]
Changing either choice switches faces. Changing both preserves the
face and exchanges the two lifts of the same point by $J_h$.
Thus the four lifts split into two pairs, one for each face of the
envelope.

A point in the interior of a perimeter edge has two lifts, also
exchanged by $J_h$. The four corners have one lift each, namely
\[
 (h+iA,jB)\pmod{\Lambda_{A,B}},
 \qquad i,j\in\{0,1\}.
\]
These are precisely the fixed points of $J_h$ on the torus. Each
has cone angle $\pi$ in the quotient. There are no other singularities.

Since $F$ is an isometry on each rectangle of the tiling, it induces
an intrinsic isometry
\begin{equation}\label{eq:quotient}
 \mathbb R^2/\Gamma_{A,B}^{h}\cong E(A,B).
\end{equation}

\newpage
\linespread{.97}\selectfont
In particular, two points $P,P'\in\mathbb R^2$ represent the same
point of the envelope if and only if
\begin{equation}\label{eq:point_equivalence}
 P'-P\in\Lambda_{A,B}
 \qquad\text{or}\qquad
 P'+P-2O\in\Lambda_{A,B}.
\end{equation}
The first relation corresponds to a translation and the second to
a half-turn.

For a single envelope the most natural choice is $h=0$, which places
a corner of the envelope at the origin and reduces
\eqref{eq:point_equivalence} to the particularly symmetric form
\[
 P'-P\in\Lambda_{A,B}
 \qquad\text{or}\qquad
 P'+P\in\Lambda_{A,B}.
\]
We retain the freedom to choose a nonzero value of $h$ because the
construction in Section~\ref{sec:proof} uses $h=g$, half the row width
$w=2g$. With the first row starting at $x_0=0$, this places a corner
of each envelope at the midpoint of the lower edge of the first row.

\endgroup
\begingroup
\linespread{.97}\selectfont
\setlength{\parskip}{2.6pt plus 1pt minus 1pt}
\setlength{\belowdisplayshortskip}{3pt}
\setlength{\abovedisplayshortskip}{2pt}
\setlength{\abovedisplayskip}{4pt}
\setlength{\belowdisplayskip}{4pt}

\subsection{The unit-square grid}

Suppose now that $A,B$ are positive integers and $h\in\mathbb Z$.
The group $\Gamma_{A,B}^{h}$ preserves the unit-square grid, and
all sides of the rectangular tiling lie on grid lines.

Index each unit square by its lower-left corner
$(u,v)\in\mathbb Z^2$. Its center is
\[
 P=\bigl(u+\tfrac12,v+\tfrac12\bigr).
\]
The image of the center determines the face and the position of the
entire square on that face.

Taking the least nonnegative residues
\[
 U=(u-h)\bmod 2A,\qquad V=v\bmod 2B,
\]
we obtain from~\eqref{eq:face_map} the square label $(f,i,j)$, where
\begin{equation}\label{eq:map}
 \begin{aligned}
 i&=\min\{U,2A-1-U\}, & j&=\min\{V,2B-1-V\},\\
 f&=(\mathbf 1_{U\ge A}+\mathbf 1_{V\ge B})\bmod 2.
 \end{aligned}
\end{equation}
Here $f$ is the face number, and $i,j$ are the column and row
indices on that face, starting at zero.

Applying~\eqref{eq:point_equivalence} to the centers of two squares
$(u,v)$ and $(u',v')$, we see that they have the same label if and
only if one of the following two systems of congruences holds.
\begin{align}
 u'-u&\equiv 0\pmod{2A}, & v'-v&\equiv 0\pmod{2B},
 \tag{D}\label{eq:diff}\\
 u'+u&\equiv 2h-1\pmod{2A}, & v'+v&\equiv -1\pmod{2B}.
 \tag{S}\label{eq:sum}
\end{align}
The half-unit offsets of the square centers cancel in the differences
and add to one in the sums. This accounts for both occurrences of
$-1$ in~\eqref{eq:sum}.

Since every half-turn in $\Gamma_{A,B}^{h}$ has its center at a
grid vertex, no nonidentity element of the group fixes a unit square
or a unit grid edge setwise. Consequently, the $4AB$ unit squares
of the translation torus are paired by $J_h$, giving precisely
$2AB$ distinct square orbits, one for each labeled square of the
envelope.

\smallskip
\textbf{Relation to the doubly covered square.}\enspace
Relations~\eqref{eq:diff} and~\eqref{eq:sum} generalize the point
equivalence of Akiyama and Nara~\cite[p.~16, Definition~1]{an06}
from a doubly covered unit square to a doubly covered rectangle.
See also Akiyama and Hirata~\cite[Definition~1]{ah05}.

Indeed, for two points $P=(x,y)$ and $P'=(x',y')$, introduce the
normalized coordinates
\[
 \widehat P=\left(\frac{x-h}{A},\frac{y}{B}\right),
 \qquad
 \widehat P'=\left(\frac{x'-h}{A},\frac{y'}{B}\right).
\]
Then condition~\eqref{eq:point_equivalence} becomes
\[
 \widehat P'-\widehat P\in 2\mathbb Z^2
 \qquad\text{or}\qquad
 \widehat P'+\widehat P\in 2\mathbb Z^2,
\]
which is precisely the equivalence relation for the doubly covered
unit square. Applying it to the centers of unit grid squares and
clearing denominators gives~\eqref{eq:diff} and~\eqref{eq:sum},
respectively.

We use this normalization only to compare the equivalence relations.
All lengths and folds are taken in the original coordinates.

\endgroup
\newpage

\subsection{From distinct square labels to an unfolding}

\begin{lemma}[Distinct square labels]\label{lem:disk}
Let $N$ be a Jordan disk made of $2AB$ unit grid squares.
If their labels in~\eqref{eq:map} are pairwise distinct, then $N$
is a unit-grid unfolding of $E(A,B)$. The image of its boundary
is a grid-edge cut tree spanning the four corners of the envelope.
\end{lemma}

\begin{proof}
There are exactly $2AB$ labels, so each surface square is covered
once. Equivalently, the squares of $N$ form a complete set of
representatives of the unit-square orbits of $\Gamma_{A,B}^{h}$.

Each surface grid edge has two incident square sides, each with
a unique lift among the squares of $N$. If one lift is internal
to $N$, the adjacent square supplies the other incidence, since $F$
is a local isometry across the open edge. The edge is then a hinge.
Otherwise both lifts are boundary edges. Pairing points with the same
image under $F$ identifies these edges by a length-preserving
isometry reversing their boundary orientations. We treat each edge
separately, even when two squares share several perimeter edges.

At a surface grid vertex the incident square sectors form a cyclic
list of four sectors at a regular vertex or two at a corner.
Each consecutive pair meets along a hinge or is joined by the
corresponding boundary pairing. Going around the list therefore
identifies all lifts of the vertex. These gluings recover the
envelope with its intrinsic metric.

Let $G=F(\partial N)$. An interior grid vertex of $N$ cannot map
to a corner of the envelope, since its four sectors would repeat
one of the two sectors there. At every interior point of $N$ the
map is thus a local isometry and covers a full neighborhood of its
image. A second preimage in $N$ would repeat part of a surface square.
Consequently $F$ maps $\operatorname{int}N$ homeomorphically onto
$E(A,B)\setminus G$.

The graph $G$ is connected, contains all four corners, and has one
disk face on the sphere. Euler's formula gives
\[
 |V(G)|-|E(G)|+1=2.
\]
Hence $|E(G)|=|V(G)|-1$, so $G$ is a tree.
All cuts and hinges follow unit grid edges.
\end{proof}

We may add here that according to Akiyama and Matsunaga~\cite[Theorem~1]{am}, any unfolding of an envelope, not necessarily a grid one, tiles the plane. Figure~\ref{fig:two} shows this for an unfolding of a $2\times3$ envelope.

\begin{center}
\orbitpicture
\figcaption{fig:two}{A tiling of the plane by an unfolding of a $2\times3$ envelope, with the orbit of one unit square highlighted.}
\end{center}

\newpage
\section{Staircase construction}\label{sec:proof}
\begingroup
\setlength{\parskip}{3pt plus .6pt minus .6pt}
\setlength{\topsep}{4pt}
\setlength{\abovedisplayskip}{4pt plus 1pt minus 1pt}
\setlength{\belowdisplayskip}{4pt plus 1pt minus 1pt}
\linespread{1.0}\selectfont

We will construct a common unfolding in the form of a staircase consisting of horizontal rows of the same length $w$ and unit height, with horizontal offsets $x_0,x_1,x_2,\ldots$. By choosing the origin of our coordinate system appropriately, we may assume without loss of generality that $x_0=0$.

\begin{center}
\stairpicture
\figcaption{fig:three}{A staircase construction giving a common grid unfolding of $E(2,8)$ and $E(4,4)$, with row width $w=4$ and horizontal offsets $(0,1,1,2,2,3,3,4)$.}
\end{center}

So, suppose we have two envelopes, $E(a,b)$ and $E(c,d)$. They should have the same area, so $ab=cd$. Set
\[
 g = \gcd(a,c),\qquad a = gp,\qquad c = gq,\qquad \gcd(p,q) = 1.
\]
The equality $ab = cd$ gives $pb = qd$, so there exists $r = \gcd(b, d)$ with
\begin{equation}\label{eq:manual}
 (a,b)=(gp,qr),\qquad(c,d)=(gq,pr).
\end{equation}
Simultaneously rotating both envelopes by $90^\circ$ exchanges $g$ and $r$ (and interchanges $p,q$). Since the rectangles are noncongruent, we have $g\ne r$ and $p\ne q$. Therefore, we may assume that $g<r$.

Consider the pair
\begin{equation}\label{eq:parameters}
 E(gp,qr)\qquad\text{and}\qquad E(gq,pr).
\end{equation}

\begingroup
\revisioncolor
\subsection{Geometric motivation}\label{sec:motivation}

\textbf{A parallelogram of slope one.}
Start with the two orientations $E(p,q)$ and $E(q,p)$ of the same envelope.
Place both lower-left corners at the origin and consider the parallelogram
\[
 P=\{(X,Y):0\le X-Y\le 1,\quad 0\le Y\le 2pq\}.
\]
This parallelogram is a common unfolding of $E(p,q)$ and $E(q,p)$ without
any rotation of either envelope. (It is not a unit-grid unfolding, since its
sloping sides cut through unit squares.) Indeed, by~\eqref{eq:point_equivalence}
with $h=0$, two points have the same image on
$E(p,q)$ exactly when their sum or difference lies in $2p\Z\times 2q\Z$.
For interior points the sum of their $X-Y$ values lies in $(0,2)$, which
contains no even integer. If their difference is $(2pi,2qj)$, then
$2pi-2qj$ is an even integer in $(-1,1)$. Hence $pi=qj$ is a multiple of $pq$
by coprimality, and $|2qj|<2pq$ forces $i=j=0$.

The map is injective on the interior of $P$ and isometric on each tile.
Its closed image has area $2pq$, so it covers $E(p,q)$.
Interchanging $p$ and $q$ gives the other folding.

\newpage
\begingroup
\linespread{.96}\selectfont
\setlength{\parskip}{2.5pt plus .6pt minus .5pt}
\setlength{\topsep}{3pt}
\textbf{How the parallelogram folds.}
Fold along the portions of the lines $X=ip$ and $Y=jq$, $i,j\in\Z$, inside $P$.
Each fold reflects one coordinate and switches faces, as in~\eqref{eq:face_map}.
In Figure~\ref{fig:fold}, region~1 lies on face~0. Across the first fold,
$X=2$, region~2 maps to $(4-X,Y)$ on face~1. Across $Y=3$, region~3 maps
to $(4-X,6-Y)$ on face~0.

\begin{center}
{\color{black}\scalebox{.95}{\foldingstrip}}
\figcaption{fig:fold}{Folding $P$ onto $E(2,3)$. The dashed segments are folds.
Matching numbers show where each region lies on the two faces, drawn in the same
coordinate system. Solid lines inside the faces show where cut edges meet.}
\end{center}

\textbf{Stretching and reassembling the parallelogram.}
Stretch horizontally by $g$ and vertically by $r$, so $(x,y)=(gX,rY)$.
By~\eqref{eq:point_equivalence}, this carries the two tilings and their point
identifications to those of the envelopes in~\eqref{eq:parameters}.
Each stretched tile still maps isometrically onto a face by successive reflections.
Thus the stretched
parallelogram is a common unfolding of $E(gp,rq)$ and $E(gq,rp)$, although it
is still not a unit-grid unfolding.
Put $H=pqr$. The stretched sheet satisfies $0\le x-(g/r)y\le g$ for $0\le y\le 2H$.

Cut along $y=H$ and turn the upper half through $180^\circ$ about $C=(gpq,H)$.
This preserves both surface images since $C=(q\cdot gp,p\cdot qr)=(p\cdot gq,q\cdot pr)$
is a tile corner in both tilings. As we verify below, the reassembled
parallelogram in Figure~\ref{fig:stretch} is again a common unfolding of
$E(gp,rq)$ and $E(gq,rp)$, though still not a unit-grid unfolding.
The turned half occupies $-g\le x-(g/r)y\le 0$
for $0\le y\le H$ and joins the lower half along $x=(g/r)y$.

Translating the sheet and both tilings by $(g,0)$ gives $0\le x-(g/r)y\le 2g$ for
$0\le y\le H$. The lower edge has width $w=2g$ and midpoint $(g,0)$, a tile corner
in both tilings. This explains the choice $h=g$.

\begin{center}
{\color{black}\scalebox{.96}{\wideningstrip}}
\figcaption{fig:stretch}{Stretching and reassembling $P$ for
$(g,r,p,q)=(2,4,1,2)$. The orange half turns about $C$.
The two copies of the cut form the new upper edge. The panels use different scales.}
\end{center}

\endgroup
\newpage
\linespread{.87}\selectfont
\setlength{\parskip}{1.6pt plus .5pt minus .5pt}
\setlength{\topsep}{1pt}
\enlargethispage{6pt}
The two sloping edges that we join already represent the same points on each
envelope, since the half-turn about $C$ pairs them. Away from the cuts and joins,
each surface is still covered exactly once.
{\revisioncolor{}By~\eqref{eq:point_equivalence}, $F$ is open, since $F^{-1}(F(U))$ is a union of isometric copies of $U$ for every open set $U$.}
If two distinct interior points had
the same image, their neighborhoods would cover a common open patch, contradicting
this single coverage.

{\revisioncolor{}The two parallelograms considered above are closely related to two
traditional methods of folding a strip into an envelope. Abel et
al.~\cite[Sections~3.2 and~5]{abel} describe these methods under the
names of winding and twisting and discuss their generalizations in
terms of rectangular billiards. Akiyama and Matsunaga~\cite[Lemmas~1
and~2]{am} study both methods and subsequently refer to them
as FF1 and FF2~\cite[Section~3]{am20}, respectively.
Matsunaga~\cite[Lemmas~2 and~3, Figures~10 and~14]{m21}
investigates these folklore foldings in greater detail.

In the initial parallelogram the two short sides are identified with
each other, as in FF1 (winding). After reassembly, each short side
is identified with itself by a half-turn about its midpoint, as in
FF2 (twisting). The construction below replaces the sloping sides
by grid paths while preserving the possibility of folding the
resulting polygon into both prescribed envelopes.}

\medskip
\looseness=-1 \textbf{Replacing the sloping sides by grid paths.}
The sloping sides cut through unit squares. To replace them by grid paths,
mark the points $V_j=(jg,jr)$, $0\le j\le pq$, on the left side.
From $V_0$ to $V_1$ choose a path $L$ of unit steps to the right and up,
beginning and ending with an upward step. This is possible since $r\ge 2$.
From $V_1$ to $V_2$ follow the
half-turned image of $L$ about $V_1$ in reverse order. Repeat this two-part
path by translation through $(2g,2r)$ and stop at $V_{pq}$. If $pq$ is odd,
the last block ends after its first half.

Translate this path by $(2g,0)$ to obtain the right side and join the ends
horizontally. The vertical step of the left path from height $y$ to $y+1$
lies on the line $x=x_y$, giving the offset of row $y$.
Lemma~\ref{lem:sequence} below shows that this staircase is a common unit-grid
unfolding of $E(gp,rq)$ and $E(gq,rp)$.

\begin{center}
{\color{black}\gridpaths}
\figcaption{fig:paths}{Two choices of $L$ for $E(2,8)$ and $E(4,4)$.
The middle staircase has offsets $(0,2,2,2,2,2,2,4)$.
The right staircase has offsets $(0,1,1,2,2,3,3,4)$, as in Figure~\ref{fig:three}.}
\end{center}

The geometry suggests three conditions on the offsets. Since each copy of $L$
begins and ends vertically, every horizontal run has length at most $g$.
Thus consecutive rows overlap. Translating a block shifts its offsets by $2g$.
Finally, the half-turn about $V_1=(g,r)$ pairs the vertical steps in rows
$t$ and $2r-1-t$, so their offsets add to $2g$. This last symmetry concerns
the path itself and need not preserve either tiling.

\subsection{A sufficient condition for a common grid unfolding}\label{sec:criterion}
We now prove directly from the square labels that these three conditions suffice.
For overlap it suffices that each shift to the right be strictly smaller
than the row width.\par
\endgroup

Set $w=2g$ and $H=pqr$. For integers $x_0,\ldots,x_{H-1}$ put
\[
 N=\bigcup_{y=0}^{H-1}[x_y,x_y+w]\times[y,y+1].
\]
\begin{lemma}[Sequence criterion]\label{lem:sequence}
Let $g,r,p,q$ be positive integers with $1\le g<r$ and $\gcd(p,q)=1$.
Set $w=2g$ and $H=pqr$.
The set $N$ is a common unit-grid unfolding of the two envelopes in~\eqref{eq:parameters}
if the following conditions hold whenever all subscripts in the condition lie between $0$ and $H-1$.
\setlength{\jot}{1.5pt}
\begin{align}
 0\le x_{y+1}-x_y&<w &&\text{(monotonicity and overlap)}, \tag{C1}\label{c:step}\\
 x_{y+2r}&=x_y+w &&\text{(translation)}, \tag{C2}\label{c:shift}\\
 x_t+x_{2r-1-t}&=w &&\text{(symmetry within the first block)}. \tag{C3}\label{c:sum}
\end{align}
\end{lemma}
\endgroup
\newpage

\begingroup
\setlength{\parskip}{3pt plus 1pt minus 1pt}
\linespread{.995}\selectfont
\begin{proof}
By~\eqref{c:step}, each successive row attaches along one segment of positive length.
Thus $N$ is a Jordan disk. It has $wH=2gpqr$ squares, exactly the required number
for either envelope. We prove that no two distinct squares have the same label.

First observe that, for any two row indices $y,z$ and integer $m$,
\[
 \begin{aligned}
 z-y=2rm&\quad\Longrightarrow\quad x_z-x_y=wm,\\
 z+y+1=2rm&\quad\Longrightarrow\quad x_z+x_y=wm.
 \end{aligned}
\]
The first identity follows by iterating~\eqref{c:shift}. For the second, write
$y=2ra+t$ and $z=2rb+u$, with $0\le t,u<2r$. Then $t+u+1=2r$ and
$a+b+1=m$, so $x_z+x_y=w(a+b)+x_u+x_t=wm$ by~\eqref{c:shift} and~\eqref{c:sum}.

Take $A=gp$, $B=qr$ and $h=g$. Suppose the squares $(x_y+\alpha,y)$ and $(x_z+\beta,z)$
with offsets $0\le \alpha,\beta<w$ have the same label. Apply the two tests of Section~\ref{sec:model}.

\textbf{Case \eqref{eq:diff}.} We have $z-y=2qrk$ for some integer $k$. Thus
\[
 x_z-x_y=wqk,\qquad wqk+\beta-\alpha\equiv0\pmod{wp}.
\]
Reducing modulo $w$ gives $\beta=\alpha$. Hence $p\mid qk$, so $p\mid k$. This makes
$z-y$ a multiple of $2pqr=2H$. As $|z-y|<H$, we have $z=y$. The squares coincide.

\textbf{Case \eqref{eq:sum}.} We have $z+y+1=2qrk$ for some integer $k$. Thus
\[
 x_z+x_y=wqk,\qquad wqk+\alpha+\beta\equiv w-1\pmod{wp}.
\]
Since $0\le \alpha+\beta\le2w-2$, reduction modulo $w$ gives $\alpha+\beta=w-1$. Again $p\mid k$.
This would make $z+y+1$ a multiple of $2H$, whereas $1\le z+y+1\le2H-1$.

Lemma~\ref{lem:disk} now gives the first unfolding. Interchanging $p$ and $q$ gives the second.
\end{proof}

\section{The formula for the offsets}\label{sec:formula}

\begin{proof}[Proof of Theorem~\ref{thm:main}]
The congruent case was settled in Section~\ref{sec:result}. Otherwise set
$g=\gcd(a,c)$ and write $a=gp$, $c=gq$. Then $\gcd(p,q)=1$ and $pb=qd$, so
$b=qr$ and $d=pr$ with $r=\gcd(b,d)$. This gives exactly the pair in~\eqref{eq:parameters}.
A quarter-turn of both rectangles exchanges $g$ with $r$ and $p$ with $q$, so we may
assume $g<r$, since $g=r$ would make the rectangles congruent.
Hence $r\ge2$.
Also $p\ne q$, so $H=pqr\ge 2r$ and the first block is complete.

By~\eqref{c:sum}, the first $r$ offsets determine the remaining $r$ offsets of the first block.
By~\eqref{c:shift}, the first block determines all subsequent offsets.
Thus, we need only choose the first $r$ offsets so that {\revisioncolor{}the completed block and its translates satisfy~\eqref{c:step}.}
\revised{As in the middle panel of Figure~\ref{fig:paths}, let $L$ follow
$(0,0)\to(0,1)\to(g,1)\to(g,r)$. Its vertical steps give $x_0=0$ and
$x_1=\cdots=x_{r-1}=g$.} Completing the block by~\eqref{c:sum} gives
\[
 (x_0,\ldots,x_{2r-1})=
 \bigl(0,\underbrace{g,\ldots,g}_{2r-2\ \mathrm{terms}},2g\bigr).
\]
Repeat this block, shifting it $2g$ columns to the right each time. Stop after
$H=pqr$ rows. Equivalently, for $0\le y<H$, take
\begin{equation}\label{eq:formula}
 \boxed{\displaystyle
 x_y=g\left(\left\lceil\frac{y}{2r}\right\rceil+
          \left\lfloor\frac{y+1}{2r}\right\rfloor\right).}
\end{equation}
Indeed, for $y=2rk+t$ with $0\le t<2r$, the ceiling equals $k$ at $t=0$ and $k+1$
elsewhere. The floor equals $k$ except at $t=2r-1$, where it equals $k+1$.

The first block has complementary entries summing to $2g$ as required by~\eqref{c:sum}.
Each subsequent block gives~\eqref{c:shift}. Within a block the increments are
$0$ or $g$ because $r\ge2${\revisioncolor{}. The increment is zero at the midpoint of each
block and at each block junction.} This gives~\eqref{c:step}. Lemma~\ref{lem:sequence} completes the proof.
\end{proof}

\endgroup
\newpage
\begingroup
\linespread{1.10}\selectfont
\setlength{\parskip}{6pt}
\renewcommand{\arraystretch}{1.2}
\begin{center}
\resizebox{\linewidth}{!}{\netpicture}
\end{center}
\vspace{-.45em}

\figcaption{fig:net}{Left, the number beside each row gives its offset
$x_y$, counting from zero. The other two panels label the same 24 squares by
their positions on the two envelopes. A positive number indicates face~0 and a
negative number indicates face~1. Positions start at 1 in the lower left of each
face and run from left to right, then from bottom to top.}

\medskip
\textbf{The net in \revised{Figure~\ref{fig:net}}.} For $E(2,6)$ and $E(3,4)$, $(g,r,p,q)=(1,2,2,3)$.
The twelve rows of width two begin at
\[
 (x_0,\ldots,x_{11})=(0,1,1,2,\ 2,3,3,4,\ 4,5,5,6).
\]
To read a cell in the diagram, use~\eqref{eq:map} with $h=1$. The printed value
is $1+i+Aj$ on face~0 and its negative on face~1. For example, the bottom row
on each face is filled by precisely the following rows of the sheet.
\begin{center}
\small
\begin{tabular}{@{}lcc@{}}
\toprule
Target & Sheet rows $y$ & Signed labels, in the same order\\
\midrule
$E(2,6)$ & $0,11$ & $(-1,1),\ (-2,2)$\\
$E(3,4)$ & $0,7,8$ & $(-1,1),\ (3,2),\ (-3,-2)$\\
\bottomrule
\end{tabular}
\end{center}

\textbf{A partial block.} For $E(1,9)$ and $E(3,3)$, $(g,r,p,q)=(1,3,1,3)$.
The nine width-two rows start at $(0,1,1,1,1,2,\,2,3,3)$. Only the first three
entries of the second block are used. The proof compares squares of these nine
rows directly, so no assumption that $2r$ divides $H$ is needed.

The construction is not unique. For example, the staircase in Figure~\ref{fig:three}
satisfies the conditions of Lemma~\ref{lem:sequence} for $(g,r,p,q)=(2,4,1,2)$,
whereas formula~\eqref{eq:formula} gives the offsets $(0,2,2,2,2,2,2,4)$.

\endgroup
\newpage
\setlength{\parskip}{4pt}
\renewcommand{\arraystretch}{1.12}

\section{Checking the construction}\label{sec:examples}
\textbf{The pair $E(5,6)$ and $E(3,10)$.} Here $(g,r,p,q)=(1,2,5,3)$.
Equation~\eqref{eq:formula} reduces to $x_y=\lceil y/2\rceil$. The net has 30 rows of width two,
starting at
\[
 0,1,1,2,2,3,3,\ldots,14,14,15.
\]
For $E(5,6)$, the two tests on page~\pageref{eq:diff} require $z-y=12k$ or $z+y+1=12k$.
In the first case $|k|\le2$, and in the second $1\le k\le4$.
The column tests in Lemma~\ref{lem:sequence} force $5\mid k$ in both cases. The only survivor
is $k=0$ in the first case, with the same row and the same column.

For $E(3,10)$, the row equations become $z-y=20k$ or $z+y+1=20k$.
The corresponding bounds are $|k|\le1$ and $1\le k\le2$, while $3\mid k$.
Again only identical squares can have the same label.

The following table illustrates the coverage of the bottom rows of the two faces.
\begin{center}\small
\begin{tabular}{@{}lcc@{}}
\toprule
Target & Sheet rows $y$ & Signed labels, in the same order\\
\midrule
$E(5,6)$ & $0,11,12,23,24$ & $(-1,1),\ (5,4),\ (-5,-4),\ (-2,-3),\ (2,3)$\\
$E(3,10)$ & $0,19,20$ & $(-1,1),\ (3,2),\ (-3,-2)$\\
\bottomrule
\end{tabular}
\end{center}

\textbf{Computational checks.} For all $2{,}898$ unordered pairs of noncongruent
integer rectangles with $ab=cd\le500$, we checked~\eqref{c:step}--\eqref{c:sum} and
compared~\eqref{eq:formula} with the block rule. In every case the starts agreed and
each labeled face square occurred exactly once on each target.

We list the shorter side first and enumerate each unordered pair once.\par
\begingroup\small
\begin{tabular}{@{}l@{}}
\textbf{for} $n=1,\ldots,500$ \textbf{do}\\
\quad \textbf{for each} pair of positive divisors $a<c\le\sqrt n$ of $n$ \textbf{do}\\
\qquad $b\gets n/a$, \ $d\gets n/c$, \ $g\gets\gcd(a,c)$, \ $r\gets\gcd(b,d)$, \ $p\gets a/g$, \ $q\gets c/g$\\
\qquad Compute $x_0,\ldots,x_{pqr-1}$ by~\eqref{eq:formula}. Check the block rule and~\eqref{c:step}--\eqref{c:sum}.\\
\qquad \textbf{for each} $(A,B)\in\{(a,b),(c,d)\}$ \textbf{do}\\
\qquad\quad Check that the $2n$ labels from~\eqref{eq:map} at $(x_y+t,y)$, $0\le y<pqr$, $0\le t<2g$, $h=g$, are distinct.
\end{tabular}\par
\endgroup

\medskip

\section{Common unfoldings of several envelopes}\label{sec:several}

The staircase constructed in Section~\ref{sec:examples} for $E(5,6)$ and
$E(3,10)$ also folds into $E(1,30)$ and $E(2,15)$.
How many pairwise noncongruent envelopes can share one unit-grid unfolding?

Fix positive integers $g<r$ and $M>1$. For any coprime factorization
$M=pq$, the staircase has $Mr$ rows of width $2g$. Since the offsets
in~\eqref{eq:formula} depend only on $g$, $r$ and $y$, changing the
factorization leaves the staircase unchanged.

Applying Lemma~\ref{lem:sequence}
with $p=d$ and $q=M/d$ shows that this staircase folds into every envelope
\[
 E\left(gd,\frac{rM}{d}\right),
 \qquad d>0,\quad d\mid M,\quad \gcd(d,M/d)=1.
\]

For $g=1$ and $r=2$, we have $x_y=\lceil y/2\rceil$, so the staircase is
\begin{equation}\label{eq:several}
 N_M=\bigcup_{y=0}^{2M-1}
 \left[\left\lceil\frac y2\right\rceil,\,
       \left\lceil\frac y2\right\rceil+2\right]\times[y,y+1].
\end{equation}
For $M=15$, the divisors $1,3,5,15$ give the four envelopes in \revised{Figure~\ref{fig:four-foldings}}, up to rotation.

\newpage
\noindent\makebox[\textwidth][c]{\fourfoldings}\par
\medskip
\figcaption{fig:four-foldings}{The four foldings of the same staircase $N_{15}$ for $n=30$.
Each copy has 30 rows of two unit squares. The dashed blue edges separate
squares that lie on opposite faces of the envelope. The light gray edges
remain flat. The $2\times15$ envelope is oriented as $E(15,2)$.}

\smallskip
\noindent To locate the folds in $E(A,B)$, take $h=1$ in~\eqref{eq:map}.
A shared vertical edge is a fold when $x\equiv1\pmod A$, and a shared
horizontal edge is a fold when $y\equiv0\pmod B$.

\newpage
\begingroup
\linespread{.96}\selectfont
\setlength{\parskip}{2pt}
\begin{proof}[Proof of Theorem~\ref{thm:arbitrarily-many}]
Choose a positive integer $m$ with $2^m\ge k$ and let
$M=\ell_1\cdots\ell_m$ be a product of $m$ distinct odd primes.
Since $M$ is square-free, every positive divisor $d$ of $M$ is coprime
to $M/d$. Hence the single staircase $N_M$ in~\eqref{eq:several} folds into
\[
 E\left(d,\frac{2M}{d}\right),\qquad d>0,\quad d\mid M.
\]
Each subset of the $m$ primes gives a different divisor $d$.
The unordered pair of side lengths is determined by the six intrinsic
distances between the four cone points, which are the two side lengths
and the diagonal, each occurring twice.
As $d$ is the unique odd side length, no two of the resulting $2^m$
envelopes are congruent. Choosing any $k$ of them proves the theorem.
\end{proof}

The full family of $2^m$ envelopes accounts for every rectangular grid envelope of surface area $4M$.

\begin{proof}[Proof of Theorem~\ref{thm:all-shapes}]
If $n=1$ or $n$ is prime, the only envelope up to congruence is $E(1,n)$,
which unfolds to a $2\times n$ rectangle. Otherwise write $n=\ell^e s$, where
$\ell$ is the repeated prime if there is one, and any prime divisor of $n$ otherwise.
Then $1\le e\le3$, $s$ is square-free and $\gcd(\ell,s)=1$. Fix
\[
 g=1,\qquad r=\ell^{\lceil e/2\rceil},\qquad
 M=n/r=\ell^{\lfloor e/2\rfloor}s.
\]
Since $n$ is composite, $r,M>1$. As $\lfloor e/2\rfloor\le1$, $M$ is square-free.
Every positive divisor $d$ of $M$ thus satisfies $\gcd(d,M/d)=1$. By Lemma~\ref{lem:sequence},
the same width-two staircase with $n=Mr$ rows and offsets~\eqref{eq:formula}
folds into $E(d,rM/d)$ for every such $d$.

Given $ab=n$, choose $d$ from $a,b$ so that the exponent of $\ell$ in $d$
is as small as possible. This exponent is at most $\lfloor e/2\rfloor$, and the
part of $d$ coprime to $\ell$ divides $s$. Hence $d\mid M$. The other side is
$n/d=rM/d$, so the same staircase serves every factorization of $n$.
\end{proof}

\begingroup
\linespread{.97}\selectfont
\section{Relation to earlier work}\label{sec:related}
\textbf{Point equivalence.} Akiyama and Hirata~\cite{ah05} use a quotient of
the plane to describe convex developments of a square envelope.
Akiyama and Nara~\cite[pp.~16--17, Proposition~1 and Theorem~1]{an06}
apply the same equivalence to general square developments and prove that
each tiles the plane. Their later formulation~\cite[Proposition~4]{an08}
gives a criterion in terms of representatives. Section~\ref{sec:model}
expresses this relation for rectangular grids using cell centers.

\textbf{Folding a given tile.} Akiyama and Matsunaga~\cite[Theorems~1, 3 and 4]{am}
establish the Conway property of envelope nets and give sufficient conditions
for marked Conway tiles to fold into envelopes. Their algorithm
\cite[Theorems~1-3 and 4-1]{am20} starts from a tile with a chosen set of
four boundary points and studies the resulting isotetrahedron or rectangle
dihedron. \looseness=-1 \revised{Matsunaga~\cite[Lemmas~1--4 and Theorems~4--9]{m21} studies
the folklore foldings FF1 and FF2 (see Section~\ref{sec:motivation}).} In Theorem~\ref{thm:main} we start with
two prescribed envelopes and construct their common net. The square labels
in~\eqref{eq:map} verify coverage for each envelope separately.

\textbf{Pairs of envelopes.} Demaine et al.~\cite[Theorem~2, conference version, and Theorem~1, journal version]{refolding}
give a common parallelogram for two equal-area rectangle dihedra with
unrestricted cuts. For integer side lengths, Theorem~\ref{thm:main} gives a
common unfolding along the original unit grid.

\textbf{Families of envelopes.}
\begingroup
For each $k$, Abel et al.~\cite[Theorem~3 and Section~5]{abel} constructed
a rectangular ribbon that folds into $k$ pairwise noncongruent envelopes.
They related these foldings to coprime factorizations of a fixed integer.

For $1<g<r$ and coprime odd integers $p,q\ge3$, Demaine et al.~\cite[Lemma~3]{fourfive}
use $(1,pq)$, $(p,q)$, $(q,p)$ and $(pq,1)$ to obtain four envelopes,
including the pair in~\eqref{eq:parameters}. Their strip has width
$gr/\sqrt{g^2+r^2}$ and length $2pq\sqrt{g^2+r^2}$, so it works for
every such factorization of $M=pq$.

However, neither construction guarantees a unit-grid unfolding.
\par\endgroup

The four envelopes for $M=15$ in Section~\ref{sec:several} also occur,
up to a common scale, in the construction of R.~Silverstein and
C.~Silverstein~\cite[Section~3 of the construction record]{silverstein}.

In our construction, fixing $g,r,M$ determines every row of the polyomino.
In particular, for $g=1$ and any $r\ge2$, consecutive rows of width two overlap
along one or two unit edges. The staircase thus stays connected at the
scale required by Theorems~\ref{thm:arbitrarily-many}
and~\ref{thm:all-shapes}.
\par\endgroup
\endgroup

\phantomsection
\pdfbookmark[1]{Disclosure of AI use}{disclosure}
\section*{Disclosure of AI use}
The results and proofs presented in this paper were developed through an iterative process involving the author and OpenAI's ChatGPT (GPT-6.2 and GPT-6.3).
The AI tools contributed to the formulation of conjectures, the development of proof strategies, the derivation of intermediate results, and the preparation of the manuscript.
The Adversarial Mathematical Manuscript Audit System (AMMA), developed by Professor Scott Baldridge, was used extensively in this process.
{\revisioncolor{}During an earlier audit using AMMA \mbox{2.0.0-candidate.6.8}~\cite{AMMA},} ChatGPT proposed the stronger form of Theorem~\ref{thm:all-shapes}
and supplied its proof.
The author independently verified the proofs {\revisioncolor{}in the draft submitted for that audit}
and assumes full responsibility for all mathematical claims and the final manuscript.

\phantomsection
\pdfbookmark[1]{References}{bibliography}

{\small
\noindent Department of Mathematics, Louisiana State University\\[1pt]
\href{mailto:tnurdi1@lsu.edu}{\texttt{tnurdi1@lsu.edu}}\par}

\end{document}